\documentclass[12pt, a4paper, leqno]{amsart}
\usepackage[utf8]{inputenc}
\usepackage{amsmath}
\usepackage{amsfonts}
\usepackage{amssymb}
\usepackage{times}
\usepackage[T1]{fontenc} 
\usepackage{url} 
\usepackage{color,esint}
\usepackage[dvipsnames]{xcolor}
\usepackage[colorlinks, allcolors=RedViolet,pdfstartview=,pdfpagemode=UseNone]{hyperref} 
\usepackage{graphicx} 
\usepackage{enumitem}
\usepackage{tabularx}
 \usepackage{mathtools}
\usepackage{tikz}
\usepackage{pgfplots}
\pgfplotsset{compat=1.15}
\usepackage{mathrsfs}
\usetikzlibrary{arrows}
\usepackage{centernot} 

\let\oldmarginpar\marginpar
\renewcommand\marginpar[1]{\-\oldmarginpar[\raggedleft\footnotesize #1]%
{\raggedright\footnotesize #1}}

\usepackage{amsthm}
\theoremstyle{plain}
\newtheorem{thm}[equation]{Theorem}
\newtheorem{lem}[equation]{Lemma}
\newtheorem{prop}[equation]{Proposition}
\newtheorem{cor}[equation]{Corollary}

\theoremstyle{definition}
\newtheorem{definition}[equation]{Definition}

\newtheorem{example}[equation]{Example}

\theoremstyle{remark}
\newtheorem{remark}[equation]{Remark}

\numberwithin{equation}{section}

\newcommand{\R}{\mathbb{R}}
\newcommand{\Q}{\mathbb{Q}}

\newcommand{\Z}{\mathbb{Z}}
\newcommand{\N}{\mathbb{N}}
\newcommand{\K}{\mathbb{K}}
\newcommand{\Rn}{{\mathbb{R}^n}}

\newcommand{\BV}{\ensuremath{\mathrm{BV}}}

\renewcommand{\phi}{\varphi}
\renewcommand{\epsilon}{\varepsilon}
\def\le{\leqslant}
\def\leq{\leqslant}
\def\ge{\geqslant}
\def\geq{\geqslant}
\def\rho{\varrho}
\def\vartheta{\theta}

\newcommand{\Phiw}{\Phi_{\text{\rm w}}}
\newcommand{\Phic}{\Phi_{\text{\rm c}}}

\def\esssup{\operatornamewithlimits{ess\,sup}}

\def\essinf{\operatornamewithlimits{ess\,inf}}

\DeclareMathOperator{\divop}{div}
\renewcommand{\div}{\divop}

\def\loc{{\rm loc}}

\newcommand{\ainc}[1]{\hyperref[defn:aInc]{{\normalfont(aInc){\ensuremath{_{#1}}}}}}
\newcommand{\adec}[1]{\hyperref[defn:aDec]{{\normalfont(aDec){\ensuremath{_{#1}}}}}}
\newcommand{\inc}[1]{\hyperref[defn:Inc]{{\normalfont(Inc){\ensuremath{_{#1}}}}}}
\newcommand{\dec}[1]{\hyperref[defn:Dec]{{\normalfont(Dec){\ensuremath{_{#1}}}}}}
\newcommand{\azero}{\hyperref[def:a0]{{\normalfont(A0)}}}
\newcommand{\aone}{\hyperref[aone]{{\normalfont(A1)}}}
\newcommand{\aonep}{\hyperref[aonep]{{\normalfont(A1$'$)}}}
\newcommand{\aonepp}{\hyperref[aonepp]{{\normalfont(A1$''$)}}}
\newcommand{\aoneppK}{\hyperref[aoneppK]{{\normalfont(A1$_\text{K}''$)}}}

\newcommand{\aonen}[1]{\hyperref[aonen]{{\normalfont(A1-\ensuremath{#1})}}}
\newcommand{\VAn}[1]{\hyperref[VA1n]{{\normalfont(VA1-\ensuremath{#1})}}}
\newcommand{\wVAn}[1]{\hyperref[wVA1n]{{\normalfont(wVA1-\ensuremath{#1})}}}
\newcommand{\condMn}[1]{\hyperref[condM]{{\normalfont(M-\ensuremath{#1})}}}

\newcommand{\balls}{\mathcal{B}}
\newcommand{\nlms}{\mathcal{N}}

\date{\today}

\begin{document}

\title{Revisiting basic assumptions of generalized Orlicz spaces}

\author{Petteri Harjulehto}
\address{Petteri Harjulehto,
Department of Mathematics and Statistics,
FI-00014 University of Helsinki, Finland}
\email{\texttt{petteri.harjulehto@helsinki.fi}}

\author{Peter Hästö}
\address{Peter Hästö, Department of Mathematics and Statistics,
FI-00014 University of Helsinki, Finland}
\email{\texttt{peter.hasto@helsinki.fi}}

\author{Jonne Juusti}
\address{Jonne Juusti,
Department of Mathematics and Statistics,
FI-20014 University of Turku, Finland}


\begin{abstract}
Generalized Orlicz spaces form a flexible framework for the study of
function spaces with nonstandard growth, including variable exponent and
double phase spaces, and spaces of bounded variation type. 
In this paper we revisit the basic assumptions and analyze properties of
modular-type functionals and $\Phi$-functions. We clarify relationships between 
properties and resolve some open technical questions. 
\end{abstract}

\maketitle


\section{Introduction}

Generalized Orlicz spaces provide a unified framework for studying function
spaces with nonstandard growth. They extend classical Lebesgue and Orlicz spaces 
and naturally appear in the analysis of variational
problems, nonlinear partial differential equations and models with
inhomogeneous or anisotropic structure. Important special cases include
variable exponent spaces, double phase spaces and their variants.

The structure of these spaces is typically described through
\emph{modulars}. In classical Orlicz theory the modular is generated by a
convex function and induces a norm e.g.\ through the Luxemburg construction.
In the generalized setting several variants of modular-type objects appear,
including semimodulars, quasimodulars and related notions. They allow us to 
handle $L^\infty$-type behavior and limits. 

The purpose of this paper is to revisit the basic framework and assumptions underlying
generalized Orlicz spaces. Some recent papers have integrated bounded variation 
type spaces with variable exponent, double phase and generalized Orlicz growth 
\cite{BerDRZ_pp, BerHHZ_pp, EleHH25, GorLM26, HarH21, HasJR_pp, Mat26}. The function 
space setup in these papers is not exactly covered by earlier results such as in 
the monograph \cite{HarH19}. In Sections~\ref{sect:modulars} and \ref{sect:modular-spaces} 
we generalize the basics of modulars and modular spaces to cover this case, as well.
In Section~\ref{sect:genOrlicz} we apply these results to generalized Orlicz spaces 
including the $BV^\phi$-type spaces from the references mentioned. 

A fundamental criterion for more advanced analysis in generalized Orlicz spaces 
is some sort of balance condition, cf.\ \cite{BarCM18, ChlGSW21, HarH19, HasO22, HasO23, HasO_pp, MaeMOS13a}, but see also \cite{AdaDKO_pp} for an approach without pointwise balance conditions. 
This so-called \aone{}-condition has been stated in slightly varying forms. 
In Section~\ref{sect:A1-nonequivalence} we give examples to show that there are some 
pathological cases where the different forms are actually not the same condition. 
However, in Section~\ref{sect:A1-equivalence} we show that they are nevertheless 
the same under the minimal \azero{} condition. Along the way we tie up some 
loose ends by answering several open questions from \cite{HarH19}. 

We conclude with the short Section~\ref{sect:compact}, wherein we answer another question 
from \cite{HarH19}, concerning complex interpolation in generalized Orlicz spaces. 


\section{Modulars and their generalizations}\label{sect:modulars}

We start with the basics in a more general framework, expanding on \cite{HarH19}. We strive 
for conditions which behave well with respect to limits. 
Note that our terminology differs from Musielak's well-known monograph \cite{Mus83}. 
Our justification for the change is that it lines up with the generally 
established terminology for norms: 
a quasi-semimodular generates a quasi-seminorm, a semimodular generates a seminorm, a quasimodular generates a quasinorm, and a modular generates a norm, see Theorem~\ref{thm:modulaarista-normiin}.

\begin{definition}\label{def:quasiConvexsemimodular}
Let $X$ be a vector space over $\mathbb K$ ($\mathbb C$ or $\mathbb R$) and let $\rho:X \to [0, \infty]$.
We consider the following properties:
\begin{enumerate}
\item[(M1)] $\rho(0_{X})=0$;
\item[(M1$'$)] $\rho(0_{X})=0$, and if $\rho(\lambda x)=0$ for every $\lambda > 0$, then $x=0_X$;
\item[(M1$''$)] $\rho(x)=0$ if and only if $x=0_X$ (\emph{positivity});
\item[(M2)] $\rho (\alpha x)=\rho(x)$ for every $x\in X$ and every $\alpha \in \mathbb K$ with 
$|\alpha|=1$;
\item[(M3)] there exists $\beta\in (0,1]$ such that $\rho\big(\beta(\theta x +(1-\theta)y) \big) \le\theta\rho(x) + (1-\theta)\rho(y)$ for every $x,y\in X$ and every $\theta \in [0,1] $ 
(\emph{almost convexity});
\item[(M3$'$)] $\rho(\theta x +(1-\theta)y) \leqslant \theta\rho(x) + (1-\theta)\rho(y)$ for every $x,y\in X$ and every $\theta \in [0,1]$ (\emph{convexity}).
\end{enumerate}
The terminology is in the following table:

\begin{center}
\begin{tabular}{c | c | c | c | c | c | c }
& (M1) & (M1$'$) & (M1$''$)& (M2) & (M3) & (M3$'$) \\
\hline
\textit{quasi-semimodular} & \checkmark && & \checkmark & \checkmark & \\
\textit{semimodular} &\checkmark &&& \checkmark& & \checkmark \\
\textit{quasimodular} & &\checkmark&&\checkmark&\checkmark& \\
\textit{modular} &&\checkmark&&\checkmark&&\checkmark\\
\end{tabular}
\end{center}
Moreover, if the function $\lambda\mapsto\rho(\lambda x)$ is increasing on $[0,\infty)$ for every $x\in X$, then $\rho$ is called \emph{increasing}.
\end{definition}

\begin{remark}
Musielak \cite{Mus83} has the following terminology: If $\rho$ satisfies (M1), (M2) and (M3$'$), it is a pseudomodular.
If $\rho$ satisfies (M1$'$), (M2) and (M3$'$), it is a semimodular, and
if $\rho$ satisfies (M1$''$), (M2) and (M3$'$), it is a modular.
\end{remark} 

\begin{example}\label{examp:modulars}
Let $X:=L^0(\Rn)$, the space of measurable functions on $\Rn$ 
(as usual, functions that coincide almost everywhere are identified). 
Let $p:\Rn \to [1, \infty)$ be measurable. 
\begin{itemize} 
\item
$\rho(f) := \int_\Rn |f(x)|^{p(x)} \, dx$ is an increasing modular that satisfies (M1$''$).
\item
$\rho(f) := \int_\Rn \infty \chi_{(1, \infty]}(|f(x)|) \, dx $ is an increasing modular that does not satisfy (M1$''$).
\item
$\rho(f) := \int_\Rn |f(x)| + \sin(|f(x)|) \, dx$ is an increasing quasimodular but not a modular, and it satisfies (M1$''$).
\item
$\rho(f) :=  \big| \int_\Rn f(x) \, dx \big|$ is an increasing semimodular in $L^1(\Rn)$ that does not satisfy (M1$'$) or (M1$''$).
\end{itemize}
\end{example}

\begin{example}
Let $1\le p<\infty$ and let $X$ be $W^{1, p}_\loc(\Rn)$ or $C^1(\Rn)$. Then
\[
u \mapsto \int_{\Rn} |\nabla u|^p \, dx 
\]
is an increasing semimodular that does not satisfy (M1$'$).
\end{example}

We note the following implications: 
(M1$''$)$\implies$(M1$'$)$\implies$(M1) and (M3$'$)$\implies$(M3).
Also, (M2) yields that $\rho(\alpha x) = \rho( |\alpha|\, x)$. 
If (M1) and (M3$'$) hold, then 
\[
\rho(\theta x) = \rho\big(\theta x + (1-\theta) 0_X\big) \le \theta \rho(x) + (1-\theta) \rho(0_X) \le \rho(x) 
\]
for all $\theta \in [0, 1]$, and thus $\rho$ is increasing.

If $\lambda \ge 1$, then (M1) and (M3) yield that 

\[
\rho(\beta x) 
= \rho \big( \beta ( \tfrac{\lambda x}{\lambda} 
+ (1-\tfrac1\lambda) 0_X )\big) \le \tfrac1{\lambda} \rho(\lambda x),
\]
 and thus 
\begin{equation}\label{equ:lambda_grt_1}
\lambda \rho(\beta x) \le \rho(\lambda x) \text{ for } \lambda \ge 1.
\end{equation}
Similarly if $\lambda \in (0,1]$, we obtain by (M1) and (M3) that
\begin{equation}\label{equ:lambda_le_1}
 \rho(\beta \lambda x) \le \lambda \rho( x) \text{ for } \lambda \in(0,1].
\end{equation}

Musielak \cite{Mus83} studies also $s$-convex functions, but not almost convex functions. 
A function $f$ is \emph{$s$-convex}, $s \in (0,1)$, if
$f(a x + b y) \le a^s f(x) + b^s f(y)$ when $a, b \in [0,1]$ and $a^s + b^s =1$. 
We show that $s$-convexity and almost convexity are distinct concepts.

\begin{figure}
\begin{tikzpicture}[line cap=round,line join=round,>=triangle 45,x=1.0cm,y=1.0cm]
\begin{axis}[
x=1.0cm,y=1.0cm,
axis lines=middle,
xmin=-0,
xmax=8,
ymin=-0,
ymax=4.2,
xtick={-0.0,1.0,...,7.0},
ytick={-0.0,1.0,...,4.0},]
\clip(-0.82,-0.44) rectangle (8,4.2);
\draw[line width=1.6pt,,smooth,samples=200,domain=1.3039999734636598E-6:12.85999999999999] plot(\x,{(\x)^(0.5)});
\draw[line width=1.6pt,color=lightgray,smooth,samples=100,domain=0:1] plot(\x,{(\x)});
\draw [line width=1.6pt,color=lightgray,domain=1:2] plot(\x,{(--1.-0.*\x)/1.});
\draw[line width=1.6pt,color=lightgray,smooth,samples=100,domain=2:12.85999999999999] plot(\x,{(\x)-1});
\begin{scriptsize}
\end{scriptsize}
\end{axis}
\end{tikzpicture}
\caption{The black function is $\frac12$-convex and the gray function is almost convex with $\beta = \frac12$.}
\label{fig:s-convex_almost_convex}
\end{figure}
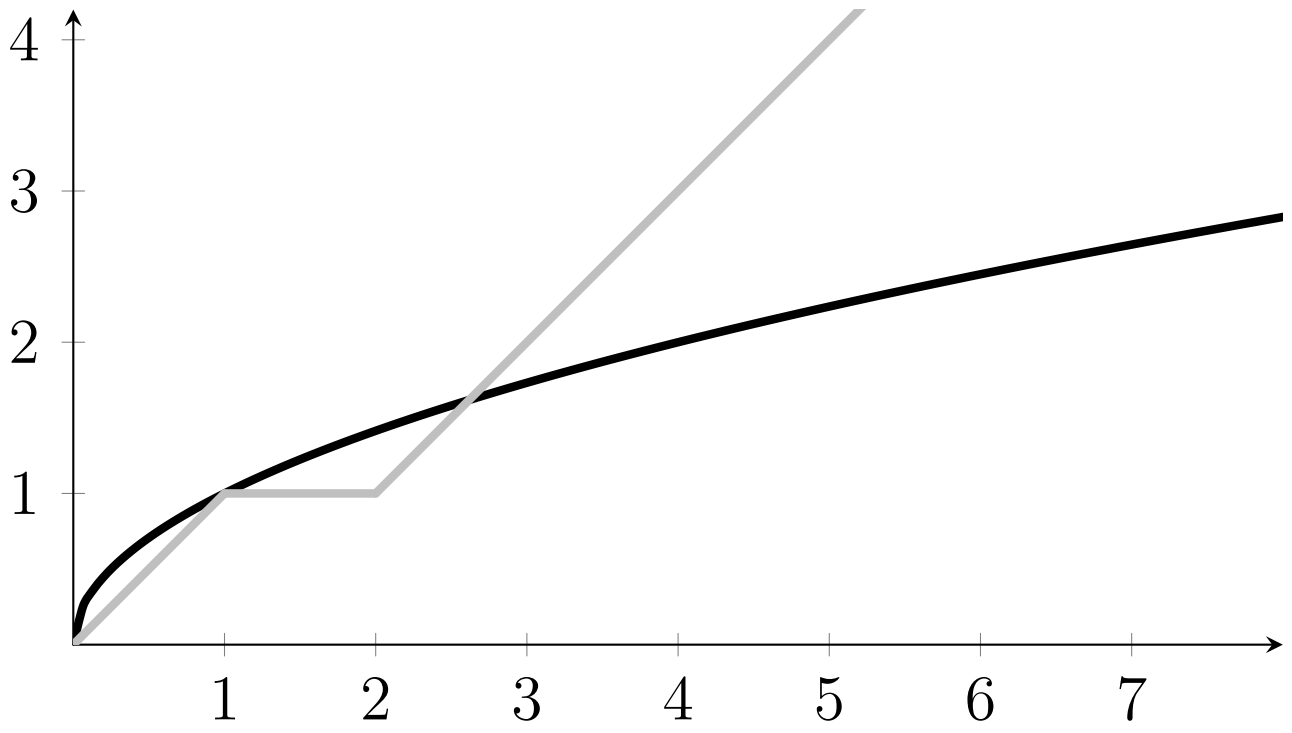

\begin{example}
Let $f:[0, \infty) \to [0, \infty)$, $f(x) = x^s$, $s\in (0,1)$, see Figure~\ref{fig:s-convex_almost_convex}. 
By concavity of $f$,
\[
f(a x + b y)\le (ax)^s + (by)^s = a^s f(x) + b^sf(y).
\]
Thus $f$ is $s$-convex. For $\beta>0$, 
\[
\frac{\lambda f(\beta \cdot 1)}{f(\lambda \cdot 1)} 
= 
\frac{\lambda \beta^s}{\lambda^s}
\approx \lambda^{1-s}\to \infty
\]
as $\lambda \to \infty$. In view of \eqref{equ:lambda_grt_1}, this means that 
$f$ is not almost convex. 
\end{example}

\begin{example}
As an almost convex but not $s$-convex function we have $g:[0, \infty] \to [0, \infty]$, 
\[
g(x) =
\begin{cases}
 x & \text{if } x \in [0, 1],\\
 1 & \text{if } x \in (1, 2],\\
x-1 & \text{if } x \in (2, \infty],
\end{cases}
\]
see Figure~\ref{fig:s-convex_almost_convex}.
Let $x=0$, $y=2$ and $b \in (\frac12, 1)$. The function $g$ is not $s$-convex since
\[
g(a\cdot 0 + b \cdot 2)=1 > b^s = b^s g(2).
\]
For the almost convexity with $\beta=\frac12$, we note that 
$\frac z2\le g(z)\le z$. 
Thus \[
g\big(\tfrac12 (ax + b y)\big) \le \tfrac12 (ax + b y) \le 
a g(x) + b g(y).
\]
\end{example}

\begin{definition}\label{defn:modular_space}
For $\rho:X \to [0,+\infty]$, we define the \emph{modular space} 
\[
X_\rho
:=\Big\{ x \in X \,\big|\, \lim_{\lambda \to 0^+} \rho(\lambda x)=0 \Big\}.
\]
\end{definition}

Note that (M1) guarantees that $X_\rho$ is non-empty. 

\begin{lem}\label{lem:modularSpace}
Let $X$ be a vector space over $\mathbb K$ and let $\rho$ satisfy (M1) and (M3).
Then
\[
X_\rho
=\left\{ x \in X \,\big|\, \rho(\lambda x)\le 1 \text{ for some }\lambda>0\right\}
=\left\{ x \in X \,\big|\, \rho(\lambda x)<\infty \text{ for some }\lambda>0\right\}.
\]
\end{lem}

\begin{proof}
Denote
\[
Y
:=\left\{ x \in X \,\big|\, \rho(\lambda x)\le 1 \text{ for some }\lambda>0\right\}
\]
and
\[
Z
:=\left\{ x \in X \,\big|\, \rho(\lambda x)<\infty \text{ for some }\lambda>0\right\}.
\]
It is clear that $Y\subset Z$. 
If $x\in X$ is such that $\lim_{\lambda \to 0^+} \rho(\lambda x)=0$, then $\rho(\lambda x)\le 1$ for small enough $\lambda>0$.
Thus $X_\rho\subset Y$.
We complete the proof by showing that $Z\subset X_\rho$.

Let $x\in Z$ and choose $\lambda_0>0$ such that $\rho(\lambda_0 x)<\infty$.
Let $\epsilon>0$, $\delta:=\frac\epsilon{1+\epsilon+\rho(\lambda_0 x)}$ and 
$\lambda\in (0, \beta\lambda_0\delta]$, where $\beta$ is from (M3).
Since (M1) and (M3) hold, we obtain by \eqref{equ:lambda_le_1} that
\[
\rho(\lambda x)
\le
\frac\lambda{\beta \lambda_0}\rho(\lambda_0 x)
\le 
\delta \rho(\lambda_0 x)
\le \epsilon.
\]
Thus $\lim_{\lambda \to 0^+} \rho(\lambda x)=0$.
\end{proof}


\section{Modular spaces}\label{sect:modular-spaces}

Next we define norms and their weaker variants along standard lines.

\begin{definition}
Let $X$ be a vector space over $\mathbb K$ ($\mathbb R$ or $\mathbb C$) and let $\| \cdot \|:X \to [0, \infty]$.
We define some properties:
\begin{enumerate}
\item[(N1)] $\|0_X\|=0$;
\item[(N1$'$)] $\| x\|=0$ if and only if $x=0_X$;
\item[(N2$^*$)] $\|\alpha x\|= \alpha \|x\|$ for every $x\in X$ and every $\alpha \in [0, \infty)$;
\item[(N2)] $\|\alpha x\|= |\alpha| \|x\|$ for every $x\in X$ and every $\alpha \in \mathbb K$;
\item[(N3)] there exists $L \ge 1$ such that $\|x +y \| \leqslant L \big(\|x\| + \|y\| \big)$ for every $x,y\in X$;
\item[(N3$'$)] $\|x +y \| \leqslant \|x\| + \|y\| $ for every $x,y\in X$.
\end{enumerate}
We use the following standard terminology:
\begin{center}
\begin{tabular}{c | c | c | c | c | c | c}
 & (N1) & (N1$'$) & (N2$^*$) & (N2) & (N3) & (N3$'$)\\
\hline
\textit{quasi-seminorm} & \checkmark &&&\checkmark& \checkmark&\\
\textit{seminorm} &\checkmark &&&\checkmark& & \checkmark\\
\textit{quasinorm} & &\checkmark&&\checkmark&\checkmark & \\
\textit{norm} & &\checkmark&&\checkmark& &\checkmark\\
\end{tabular}
\end{center}
\end{definition}

Note that (N1$'$)$\implies$(N1), (N2)$\implies$(N2$^*$), and (N3$'$)$\implies$(N3).
Further, (N2$^*$) implies that $\|0_X\| = \|0 x\| = 0 \|x\|$, and thus $\|0_X\|=0$, i.e.\ 
(N2$^*$)$\implies$(N1). We assumed that $\|x\| \ge 0$ for all $x\in X$ but this also follows from (N1), (N2) and (N3): 
$0 = \|0_X\| = \|x + (-x) \| \le L ( \|x\| + \|-x\|) = 2L \|x\|$ and hence $\|x\| \ge 0$ for all $x \in X$.

\begin{example}
Let $\Omega \subset \Rn$ be bounded.
Let $u \in L^1(\Omega)$ and set
\[
V(u) = \sup \bigg\{ \int_\Omega u \div w\, dx \,\Big|\, w \in C^1_0(\Omega; \Rn), |w|\le 1\bigg\}.
\]
This variation of $u$ is a seminorm, but not a norm, in $\{u \in L^1(\Omega) : V(u) < \infty \}$.
However $u \mapsto \|u\|_{L^1(\Omega)} + V(u)$ is a norm in the same space.
For more details about spaces of bounded variation, see \cite{AmbFP00}. 
\end{example}

\begin{definition}
For $x \in X_\rho$, we set
\[
\|x\|_\rho := \inf \Big\{ \lambda>0 \,\Big|\,\rho\left( \frac{x}{\lambda} \right) \leqslant 1 \Big\},
\]
and for $x \in X \setminus X_\rho$ we set $\|x\|_\rho := \infty$.
We call $\|\cdot \|_\rho$ the \emph{Luxemburg (quasi-semi)norm}.
\end{definition}

We next relate the properties of the modular with the properties of the 
Luxemburg norm. 

\begin{prop}\label{prop:LuxemburgNorm}
Let $X$ be a vector space over $\mathbb K$. 
\begin{enumerate}
\item 
If $\rho$ satisfies (M1), then $\| \cdot\|_\rho$ satisfies (N1) 
and (N2$^*$). 
\item If $\rho$ satisfies (M1) and (M2), 
then $\| \cdot\|_\rho$ satisfies (N2).
\item If $\rho$ satisfies (M1$'$) and (M3), then $\| \cdot\|_\rho$ satisfies (N1$'$).
\item If $\rho$ satisfies (M3), 
then $\| \cdot\|_\rho$ satisfies (N3) with $L= \beta^{-1}$.
\item If $\rho$ satisfies (M3$'$), 
then $\| \cdot\|_\rho$ satisfies (N3$'$). 
\end{enumerate}
\end{prop}

\begin{proof}
(1) By (M1),
\[
\|0_X\|_\rho := \inf \left\{ \lambda>0 \,\Big|\,\rho\left( \frac{0_X}{\lambda} \right) \leqslant 1 \right\}
=\inf \{ \lambda>0 \mid 0 \leqslant 1 \} =0
\]
so (N1) holds. If $\alpha\in(0, \infty)$, then (N2$^*$) follows from
\[
\| \alpha x\|_\rho = \inf \left\{ \lambda>0 \,\Big|\,\rho\Big( \frac{\alpha x}{\lambda} \Big) \leqslant 1 \right\}
= \alpha \inf \left\{ \frac{\lambda}{\alpha} >0 \,\Big|\,\rho\Big( \frac{x}{\lambda/\alpha} \Big) \leqslant 1 \right\} = \alpha\, \|x\|_\rho.
\]
If $\alpha =0$, then we obtain by (N1) that $\| 0 x\|_\rho = \|0_X\|_\rho =0 = 0 \|x\|_\rho$.

(2) Let $\alpha \in \mathbb K$.
If $\rho$ satisfies (M2), then $\rho( \frac{\alpha x}{\lambda}) =
\rho( \frac{|\alpha|\, x}{\lambda})$ and $\|\alpha x\|_\rho = |\alpha|\, \|x\|_\rho$ follows as in 
(1). 

(3) Let $x \in X$ with $\|x\|_\rho =0$. By the definition of the norm, 
$\rho(\frac x{\lambda'}) \le 1$ for arbitrarily small $\lambda' >0$. 
By \eqref{equ:lambda_le_1}, $\rho( \beta \lambda \frac x{\lambda'} ) \le \lambda \rho( \frac x{\lambda'} ) \le \lambda \le 1$ for all $\lambda \in (0, 1]$. Thus $\rho(\beta \lambda x)\le 1$ for all $\lambda >0$.
Let $M>1$. By \eqref{equ:lambda_grt_1}, $\rho( \beta \lambda x) \le \tfrac{1}{M} \rho(M \lambda x ) \le \tfrac1M$, and so $\rho(\beta \lambda x)= 0$ for all $\lambda >0$.
Thus $x=0_X$ by (M1$'$).

(4)\&(5) Let $x,y\in X$.
If $\|x\|_\rho+\|y\|_\rho=\infty$, then $\|x+y\|_\rho\leq L \big(\|x\|_\rho+ \|y\|_\rho \big)$ for every $L \ge 1$.
Hence we may suppose that $\|x\|_\rho+\|y\|_\rho<\infty$.
Let $\beta$ be the constant from (M3).
Let $\lambda>\|x\|_\rho$ and $\mu>\|y\|_\rho$ so that $\rho(\frac x\lambda) \le 1$ and 
$\rho(\frac y\mu) \le 1$.
Then by (M3),
\[
\rho\Big(\frac{x+y}{\beta^{-1}(\lambda+\mu)}\Big)
= \rho\bigg(\beta\Big(\frac{\lambda}{(\lambda+\mu)}\frac{x}{\lambda}+\frac{\mu}{(\lambda+\mu)}\frac{y}{\mu}\Big)\bigg)
\le \frac{\lambda}{\lambda+\mu}\rho\Big(\frac{x}{\lambda}\Big)+\frac{\mu}{\lambda+\mu}\rho\Big(\frac{y}{\mu}\Big)
\le 1,
\]
and it follows from the definition of $\|\cdot\|_\rho$ that $\|x+y\|_\rho\leq \beta^{-1}(\lambda+\mu)$.
Since such $\lambda$ and $\mu$ can be chosen arbitrarily close to $\|x\|_\rho$ and $\|y\|_\rho$, respectively, (N3) holds with $L:=\beta^{-1}$. When $\beta=1$, this gives (5).
\end{proof}

The next example shows that (M1$'$) does not imply (N1$'$) on its own, i.e.\ Proposition~\ref{prop:LuxemburgNorm}(3) does not hold without (M3).

\begin{example}
Let $X:=\R$ and $\rho(t) := \min\{|t|, 1\}$. Then $X_\rho = \R$ and $\|x\|_\rho =0$ for all $x \in \R$ so that (N1$'$) fails. However, $\rho$ satisfies (M1$''$). It does not satisfy (M3), since \eqref{equ:lambda_grt_1} does not hold: for every 
$\beta >0$ and $x>1$, we have
$\rho(\lambda x)=1$ and $\lambda \rho(\beta x) \to \infty$ 
as $\lambda \to \infty$.
\end{example}

By Lemma \ref{lem:modularSpace}, $x\in X_\rho$ if and only if there exists $\lambda>0$ such that $\rho(\frac x\lambda)\le 1$.
Thus
\[
\left\{ \lambda>0 \,\Big|\,\rho\Big( \frac{x}{\lambda} \Big) \leqslant 1 \right\}
\neq\emptyset
\]
if and only if $x\in X_\rho$, and therefore $\|x\|_\rho<\infty$ if and only if $x\in X_\rho$.
This together with Proposition~\ref{prop:LuxemburgNorm} yields the following theorem.

\newpage
\begin{thm}\label{thm:modulaarista-normiin}
Let $X$ be a vector space over $\K$.
\begin{itemize}
\item If $\rho$ is a quasi-semimodular in $X$, then $\| \cdot\|_\rho$ is a quasi-seminorm in $X_\rho$;
\item If $\rho$ is a semimodular in $X$, then $\| \cdot\|_\rho$ is a seminorm in $X_\rho$;
\item If $\rho$ is a quasimodular in $X$, then $\| \cdot\|_\rho$ is a quasinorm in $X_\rho$;
\item If $\rho$ is a modular in $X$, then $\| \cdot\|_\rho$ is a norm in $X_\rho$.
\end{itemize}
\end{thm}

The next propositions encapsulate the main properties that we need regarding modular spaces. 
Here we need that $\rho$ is increasing.
The proofs follow \cite{DieHHR11, Koz88}.

\begin{prop}\label{prop:modular}
Let $X$ be a vector space over $\K$, $\rho$ an increasing quasi-semimodular on $X$, and $x \in X$.
Denote by $\beta$ the constant in (M3).
Then
\begin{enumerate}
\item $\|x\|_\rho<1\implies \rho(x)\le 1\implies \|x\|_\rho\leqslant 1$ (the unit ball property);
\item if $\|x\|_\rho < 1$, then $\beta\rho(x)\leqslant \|x\|_\rho$;
\item if $\|x\|_\rho > 1$, then $\rho(x)\geqslant\beta\|x\|_\rho$;
\item $\|x\|_\rho \leqslant \beta^{-1}\rho(x)+1$ for every $x \in X$.
\end{enumerate}
\end{prop}
\begin{proof}
If $\|x\|_\rho<1$, then we can choose $\lambda\in(\|x\|_\rho,1)$ so that $\rho(\frac x\lambda)\le 1$.
By first using that $\rho$ is increasing and then the definition of $\|\cdot\|_\rho$, we have
\[
\rho(x)
\le \rho\Big(\frac{x}{\lambda}\Big)
\le 1.
\]
If $\rho(x)\le 1$, it follows immediately from the definition, that $\|x\|_\rho\leq 1$.
Thus (1) is proven.

Next we prove (2).
Suppose first that $0\leq \|x\|_\rho< \beta$.
By the definition of $\|\cdot\|_\rho$, $\rho(\frac x\lambda)\le 1$ for 
$\lambda\in(\|x\|_\rho,\beta]$.
By \eqref{equ:lambda_le_1}, 
\[
\rho(x)
= \rho\Big(\beta\frac{\lambda}{\beta}\frac{x}{\lambda}\Big)
\le \frac{\lambda}{\beta}\rho\Big(\frac{x}{\lambda}\Big)
\le \frac{\lambda}{\beta}.
\]
When $\lambda\to \|x\|_\rho$, we obtain that $\beta\rho(x)\leqslant \|x\|_\rho$.
On the other hand, if $\beta\leq \|x\|_\rho<1$, then by (1) we have $\rho(x)\le 1 \le \beta^{-1} \|x\|_\rho$. 

Then we prove (3).
Suppose first that $\beta^{-1}< \|x\|_\rho$,
and choose $\lambda\in [\beta^{-1},\|x\|_\rho)$.
From the definition of $\|\cdot\|_\rho$ it follows that $\rho(\frac x\lambda)>1$.
Since $\frac1{\beta \lambda} \le 1$, \eqref{equ:lambda_le_1} yields that 
\[
1
< \rho\Big(\frac{\beta x}{\beta\lambda}\Big)
\le \frac{1}{\beta\lambda}\rho(x).
\]
Thus $\beta\lambda<\rho(x)$ for every $\lambda\in[\beta^{-1},\|x\|_\rho)$, and therefore $\beta\|x\|_\rho\leq\rho(x)$.
Suppose then that $1< \|x\|_\rho\leq \beta^{-1}$.
By the definition of $\|\cdot\|_\rho$ we have $\rho(x)\ge 1\ge\beta\|x\|_\rho$.
Thus (3) is proven.
Finally, (4) follows immediately from (3).
\end{proof}

\begin{lem} \label{lem:zero_seq}
Let $\rho$ be an increasing quasi-semimodular on $X$. Let $(x_k)$ be a sequence from $X_\rho$.
Then $\lim_{k \to \infty}\|x_k\|_\rho = 0$ if and only if $\lim_{k \to \infty}
\rho(\lambda x_k) = 0$ for every $\lambda>0$.
\end{lem}
\begin{proof}
Assume first that $\|x_k\|_\rho \to 0$. Let $K>1$, $\lambda>0$ and let $\beta$ be from (M3). Then
$\|K\lambda \beta^{-1}x_k\|_\rho < 1$ for large $k$.
Thus $\rho(K\lambda \beta^{-1}x_k) \le 1$ for large~$k$ by the unit ball property (Proposition~\ref{prop:modular}(1)). Hence by~\eqref{equ:lambda_grt_1},
\[
\rho(\lambda x_k) \le \frac{1}K \rho (K\lambda \beta^{-1}x_k) \le \frac1K
\]
for any $K>1$ and every large $k$. This implies $\rho(\lambda x_k) \to 0$. 

Assume now that $\rho(\lambda x_k) \to 0$ for every $\lambda>0$. Then
$\rho(\lambda x_k) \le 1$ for large $k$. 
By the unit ball property (Proposition~\ref{prop:modular}(1)) and (N2),
$\|x_k\|_\rho \le \frac1\lambda$ for the same $k$. Since
$\lambda>0$ was arbitrary, we get $\|x_k\|_\rho \to 0$. 
\end{proof}

\begin{definition}
Let $\rho$ be a quasi-semimodular on $X$ and $x_k, x \in X_\rho$. We say that $x_k$ is 
\emph{modular convergent}
(also known as $\rho$-convergent) to $x$ if there exists $\lambda >0$ such that $\rho\left( \lambda \left( x_k-x \right) \right) \to 0$.
\end{definition}

The following is proved exactly as \cite[Lemma~3.3.3]{HarH19}, so the proof is omitted.

\begin{prop}
Let $\rho$ be an increasing quasi-semimodular on $X$. Then modular convergence and norm convergence are equivalent if and only if $\rho(x_k)\to 0$ implies $\rho(2x_k) \to 0$. 
\end{prop}
%
%

If either of the equivalent conditions in the previous proposition holds, then we say that the 
quasi-semimodular satisfies the {\it weak $\Delta_2$-condition.}
From the above we get 

\begin{prop}\label{prop:modulartrick}
Let $\rho$ be an increasing quasi-semimodular on $X$ that satisfies the weak $\Delta_2$-condition.
Then for every $\epsilon >0$ there exists $\delta >0$ such that $\rho(f)\leqslant \delta$ implies $\|f\|_{\rho}\leqslant \epsilon$.
\end{prop}

The next example shows that a $\|\cdot\|_\rho$-Cauchy-sequence might behave counter-intuitively 
if we work with a semimodular. 

\begin{example}
In Example~\ref{examp:modulars} we noted that
\[
\rho(f) := \bigg | \int_\R f(x) \, dx \bigg|
\]
is an increasing semimodular on $L^1(\R)$.
Consider $f_m := \chi_{[0,m]} - \chi_{[-m, 0)}$ for $m \in \N$.
Since
\[
\rho(f_m - f_n) = \bigg | \int_\R f_m(x) - f_n(x) \, dx \bigg| = |0-0|=0
\]
for all $m,n \in \N$, also $\|f_m- f_n\|_\rho=0$ for all $m, n \in \N$ and 
so $(f_m)$ is a $\|\cdot\|_\rho$-Cauchy sequence.
The sequence $(f_m)$ converges pointwise to $f := \chi_{[0,\infty)} - \chi_{(-\infty, 0)}$.
But $f \not\in X_\rho$, and hence $f$ is not a limit of $(f_m)$ in $X_\rho$. Let $g\equiv 0$ 
be the zero function. 
Then $f_m \to g$ in $X_\rho$, but $f_m \not\to g $ pointwise. 
\end{example}

\section{Generalized Orlicz spaces}\label{sect:genOrlicz}

Let $(A, \Sigma, \mu)$ be a $\sigma$-finite, complete measure space.
We now study the case that $X$ is $L^0(A, \mu)$, the set of $\mu$-measurable functions defined on $A$. 
A function $f:[0,\infty)\to [0,\infty]$ is \textit{almost increasing} (more precisely, $a$-almost increasing) if there
exists $a \ge 1$ such that $f(s) \le a f(t)$ for all $s \le t$.
\textit{Almost decreasing} is defined analogously.
By \textit{increasing} we mean that the inequality holds for $a=1$, similarly for \textit{decreasing}.

\begin{definition}\label{def:weak-Phi-function}
We say that $\phi: A \times [0, \infty] \to [0, \infty]$ is a 
\textit{weak $\Phi$-function}, and write $\phi \in \Phiw(A, \mu)$, if 
the following conditions hold:
\begin{enumerate}
\item
$x \mapsto \phi(x, |f(x)|)$ is $\mu$-measurable for every $\mu$-measurable $f:A\to [-\infty, \infty]$. 
\item
$t \mapsto \phi(x, t)$ is increasing for $\mu$-a.e.\ $x \in A$. 
\item
$\displaystyle \phi(x, 0) = \lim_{t \to 0^+} \phi(x,t) =0$ and $\displaystyle \phi(x, \infty) =\lim_{t \to \infty}\phi(x,t)=\infty$
for $\mu$-a.e.\ $x \in A$.
\item
$t \mapsto \frac{\phi(x, t)}t$ is $a$-almost increasing on $(0,\infty)$ for $\mu$-a.e.\ $x \in A$ with 
constant $a\ge 1$ independent of $x$.
\end{enumerate}
If $\lambda \mapsto \phi(x,\lambda)$ is additionally convex on $[0, \infty]$ 
and left-continuous on $(0, \infty]$, then $\phi$ is a 
\textit{convex $\Phi$-function} and we write $\phi \in \Phic(A, \mu)$. 
If $\Omega$ is an open subset of $\Rn$, and $\mu$ is the $n$-dimensional Lebesgue measure we omit $\mu$ and abbreviate $\Phiw(\Omega)$ and $\Phic(\Omega)$. Moreover if $\phi$ is independent of $x$ we drop the set and write $\Phiw$ and $\Phic$.
\end{definition}

For every $\phi \in \Phiw(A, \mu)$ we set
\[
\rho_\phi(f) := \int_A \phi(x, |f(x)|) \, d \mu.
\]
We abbreviate $X_{\rho_\phi}$ by $L^\phi(A, \mu)$, and $\|\cdot\|_{\rho_\phi}$ by $\|\cdot\|_{\phi}$.
Previously, we have derived properties of $\rho_\phi$ and $L^\phi$ directly \cite{HarH19}, 
but in this paper we obtain them as special cases of modular spaces. The 
advantage of this approach is that in addition to this classical case, 
our formulation covers also other types of quasi-semimodulars and quasi-seminorms based on weak 
$\Phi$-functions, such as the following. 

\begin{example}
Let $I:=[a, b]$, $f:I \to \R$ and $\phi \in \Phiw(I)$.
In \cite{HasJR_pp}, we defined the functional
$V_I^\phi : \R^I \to [0, \infty]$ by
\[
V_I^\phi(f) := 
\sup_{(x_k)} \sum_{k=1}^{n-1} \sup_{x \in [x_k, x_{k+1}]} \phi\Big(x, \frac{|f(x_{k+1})-f(x_k)|}{x_{k+1}-x_k}\Big) (x_{k+1}-x_k),
\]
where the first supremum is taken over all partitions $a=x_1<\ldots<x_n=b$ of $I$.
Then $V_I^\phi$ is a quasi-semimodular \cite[Lemma 3.4]{HasJR_pp}. 
Moreover, if $\phi \in \Phic(I)$, then $V_I^\phi$ is a semimodular. 
\end{example}

The \emph{conjugate function} of $\phi \in \Phiw(A, \mu)$ is defined as
\[
\phi^*(x, t) := \sup_{s \ge 0}\big(st- \phi(x, s) \big)
\]
and it satisfies $\phi^* \in \Phic(A, \mu)$ \cite[Lemma~2.5.8]{HarH19}. 

\begin{example}
Let $\Omega \subset \Rn$ be an open set and $\phi \in \Phiw(\Omega)$. 
In \cite{EleHH25}, we defined for $u\in L^1(\Omega)$ that 
\[
\rho_{V,\phi}(u):=\sup\bigg\{ \int_\Omega u \div w - \phi^*(x, |w|)\, dx \,\Big|\, w \in C^1_0(\Omega; \Rn)\bigg\}
\]
and 
\[
V_\phi(u, \Omega):=
\sup\bigg\{ \int_\Omega u \div w \, dx \,\Big|\, w \in C^1_0(\Omega; \Rn), \| w \|_{\phi^*}\le 1 \bigg\}.
\]
Moreover we set
$\|u\|_{\BV^\phi}:= \|u\|_{L^\phi(\Omega)} + V_\phi(u, \Omega)$.
Then $\rho_{V,\phi}$ is a left-continuous semimodular in $L^1(\Omega)$ \cite[Lemma 4.7]{EleHH25}, and hence $\|\cdot\|_{\rho_{V,\phi}}$ is a seminorm by Theorem~\ref{thm:modulaarista-normiin}. 
Further, $V_\phi$ is a seminorm 
and $\|\cdot\|_{\BV^\phi}$ is a quasinorm 
\cite[Lemma 4.6]{EleHH25}. 
Moreover, $V_\phi$ and $\| \cdot \|_{\rho_{V,\phi}}$ are comparable in the space
$\{u \in L^1(\Omega) : \| u \|_{\BV^\phi}<\infty\}$ \cite[Lemma 4.8]{EleHH25}.
\end{example}

We now return to general properties of weak $\Phi$-functions. 
The next example shows that condition (4) of Definition~\ref{def:weak-Phi-function} might hold with constant $a=1$ even if $\phi$ is not convex.

\begin{example}
Let $\phi(t) := t + \chi_{(1,\infty)}(t) t^2$. 
One can easily see that (1), (2) and (3) of Definition~\ref{def:weak-Phi-function} hold.
For (4) we note that
\[
\frac{\phi(t)}{t} = \begin{cases}
1 &\text{if } t \in (0, 1] \\
t+1 &\text{if } t \in(1, \infty] 
\end{cases}
\]
is increasing. Thus $\phi \in \Phiw$. Additionally, $\phi$ is also left-continuous due 
to the jump at $1$ it is not convex.
\end{example}

\begin{prop}\label{prop:generalized_Orlicz}
If $\phi \in \Phiw(A, \mu)$ or $\phi \in \Phic(A, \mu)$, then $\rho_\phi$ is an increasing quasimodular or an increasing modular, respectively.
\end{prop}

\begin{proof}
We first prove (M1$'$).
Since $\phi(x, 0) =0$ by (3) of Definition~\ref{def:weak-Phi-function}, we obtain $\rho_\phi(0) =0$. 
Assume that $\rho_\phi(\lambda f) =0$ for every $\lambda >0$. If $f(x) \neq 0$, then $\lambda |f(x)| \to \infty$, when $\lambda \to \infty$. Hence almost everywhere in the set $\{x \in A: f(x) \neq 0\}$ we have $\phi(x, \lambda |f(x)|) \to \infty$ as $\lambda \to \infty$. By Fatou's lemma, 
\[
\int_A \liminf_{\lambda \to \infty}\phi(x, \lambda |f(x)|) \, d \mu \le \liminf_{\lambda \to \infty}\int_A \phi(x, \lambda |f(x)|) \, d\mu =0,
\]
and hence $f(x) =0$ almost everywhere.

(M2) follows from $\phi(x, |{-\lambda}|) = \phi(x, |\lambda|)$. 

We then prove (M3) and (M3$'$), and assume that $\theta \in [0, 1]$. Since $t \mapsto \phi(x, t)$ is increasing by (2) of Definition~\ref{def:weak-Phi-function} and $t \mapsto \frac{\phi(x, t)}t$ is $a$-almost increasing by (4) of Definition~\ref{def:weak-Phi-function} we obtain
\[
\begin{split}
\phi\big(x, \tfrac1{2a}|\theta f +(1-\theta) g|\big)
&\le \phi\big(x, \max\big\{ \tfrac\theta{a} |f|, \tfrac{1-\theta}{a} |g|\big\}\big)\\
&\le \max\big\{ a \tfrac{\theta}{a}\phi(x, |f|), a \tfrac{1-\theta}{a} \phi(x, |g|) \big\}
\le \theta \phi(x, |f|) + (1-\theta) \phi(x, |g|).
\end{split}
\]
If $\phi\in \Phic(A, \mu)$, then 
\[
\phi(x, |\theta f +(1-\theta) g|) \le \phi\big(x, \theta |f| +(1-\theta) |g|\big)\le \theta \phi(x, |f|) + (1-\theta) \phi(x, |g|).
\] 
Integrating over $x\in A$, we obtain that 
$\rho_\phi \big( \tfrac1{2a}(\theta f +(1-\theta) g) \big) \le \theta \rho_\phi(f) + (1-\theta) \rho_\phi(g)$
and $\rho_\phi( \theta f +(1-\theta) g ) \le \theta \rho_\phi(f) + (1-\theta) \rho_\phi(g)$.

Finally $\rho_\phi$ is increasing since $t \mapsto \phi(x, t)$ is increasing by (2) of Definition~\ref{def:weak-Phi-function}. 
\end{proof}

Now Theorem~\ref{thm:modulaarista-normiin} and Proposition~\ref{prop:generalized_Orlicz} yield an alternative proof for Lemma 3.2.2 of \cite{HarH19}:

\begin{cor}\label{cor:generalized_Orlicz}
If $\phi \in \Phiw(A, \mu)$ or $\phi \in \Phic(A, \mu)$, then $\|\cdot\|_\phi$ is a quasinorm
or a norm, respectively.
\end{cor}

\begin{definition}
Let $f: A\times (0,\infty) \to [0,\infty]$ and $p, q > 0$. We say that $f$ satisfies 
\begin{itemize}
\item[(aInc)$_p$]\label{defn:aInc}\label{defn:Inc}
if there exists $a\ge 1$ such that $\frac{f(x,s)}{s^p}\le a \frac{f(x,t)}{t^p}$ 
for $\mu$-a.e.\ $x\in A$ and all $0 < s < t$; and
\item[(aDec)$_q$]\label{defn:aDec}\label{defn:Dec}
if there exists $a\ge 1$ such that $\frac{f(x,t)}{t^q}\le a \frac{f(x,s)}{s^q}$ 
for $\mu$-a.e.\ $x\in A$ and all $0 < s <t$.
\end{itemize}
If the condition holds with $a=1$, then we use \inc{p} and \dec{q}. 
\end{definition}
 
In Lemma 3.1.6 of \cite{HarH19}, we showed that if $\phi \in \Phiw(A, \mu)$ satisfies \dec{q} 
for some $q \ge 1$, then $\rho_\phi(f_j - g_j) \to 0$
implies $|\rho_\phi (f_j) - \rho_\phi(g_j)| \to 0 $ provided that $(\rho_\phi(f_j))$ is bounded. The next example shows that this does not hold if \dec{q} is replaced by \adec{q}, and hence it gives a negative answer to Question 3.1.5 of \cite{HarH19}.

\begin{example}
Let $B:= B(0,1)$, $\phi(t) := t^2+\chi_{(1,\infty)}(t)$. Then $\phi \in \Phiw(B)$ 
satisfies \adec{2}. However, $\phi$ does not satisfy \dec{q} for any $q\ge 1$ since
\[
\frac{\phi(1)}{1^q} = 1 < 2 = \lim_{t \to 1^+} \frac{\phi(t)}{t^q}.
\]
We define $f_j := 1+ \frac1j$ and $g_j :=1$ for $j \in \N$. Then $f_j, g_j \in L^\phi(B)$. 
We obtain
\[
\rho_\phi(f_j - g_j) = \int_{B} \phi\big(\tfrac{1}{j} \big) \, dx = \int_{B} (\tfrac{1}{j})^2 \, dx \to 0 
\]
and
\[
|\rho_\phi(f_j) - \rho_\phi(g_j)| = \bigg|\int_{B} \phi(f_j) \, dx - \int_{B} \phi(g_j) \, dx \bigg| 
= |B| \Big| (1+\tfrac1j)^2 +1 - 1 \Big| \to |B| >0
\]
as $j \to \infty$.
\end{example}


\section{Non-equivalence of (A1)-conditions}
\label{sect:A1-nonequivalence}

In this section, we study different formulations of the (A1)-condition. 
Typically, some properties are assumed to hold almost everywhere. However, it is not 
always clear what the exceptional set may depend on. We clarify this using very 
explicit notation. 
Let $\Omega\subset\R^n$ be an open set and $\phi\in\Phiw(\Omega)$.
For $A$ measurable, we write
\[
\phi^-_A(t):= \essinf_{x\in A \cap \Omega}\phi(x, t)
\qquad\text{and}\qquad
\phi^+_A(t):= \esssup_{x\in A\cap \Omega}\phi(x, t).
\]
Moreover, we define  $\phi^{-1}(x,\tau)
=\inf\{t\ge 0\mid\phi(x,t)\geq \tau\}$.
Denote by $\balls$ and $\nlms$ the collections of open balls of $\R^n$ 
and sets of zero measure, respectively.

\begin{enumerate}
\item[\aone]\label{aone}%
$\exists\;\beta\in(0,1]$ : $\forall\;B\in\balls$ :
$\exists\;E\in\nlms$ : $\forall\;x,y\in(B\cap\Omega)\setminus E$ :
$\forall\;t\in[1, \frac1{|B|}]$ :
\[\beta \phi^{-1}(x,t)\le\phi^{-1}(y,t).\]

\item[\aonep]\label{aonep}%
$\exists\;\beta'\in(0,1]$ : $\forall\;B\in\balls$ :
$\exists\;E\in\nlms$ : $\forall\;x,y\in(B\cap\Omega)\setminus E$ :
$\forall\;t\in[0,\infty]$ :
\[ \phi(y,t)\in\bigg[1,\frac1{|B|}\bigg]\implies
\phi(x,\beta' t)\le\phi(y,t).\]


\item[\aonepp]\label{aonepp}%
$\exists\;\beta''\in(0,1]$ : $\forall\;B\in\balls$ :
$\forall\;t\in[0,\infty]$ :
\[ \phi_B^-(t)\in\bigg[1,\frac1{|B|}\bigg]\implies
\phi_B^+(\beta'' t)\le\phi_B^-(t).\]

\item[\aoneppK]\label{aoneppK}%
$\forall\;K \in[1,\infty)$ : $\exists\;\beta''_K\in(0,1]$ :
$\forall\;B\in\balls$ : $\forall\;t\in[0,\infty]$ :
\[ \phi_B^-(t)\in\bigg[1,\frac K{|B|}\bigg]\implies
\phi_B^+(\beta''_K t)\le\phi_B^-(t).\]
\end{enumerate}

\begin{remark}
Different versions of this condition have been called \aone{}. Our terminology follows \cite{HarH19}, where \aone{} was developed. Condition \aonep{} was used in \cite{HarH19}.
Condition \aonepp{} is a slight modification of the condition presented in \cite{Has15} and 
\aoneppK{} is a more versatile version of it.
\end{remark}

The connections between the above (A1)-type conditions are as follows.

\begin{thm}\label{thm:A1-implications}
Let $\Omega\subset\R^n$ be an open set.
For all $\phi \in \Phiw(\Omega)$ the following implications hold:
\[ 
\text{\aone} \,\implies\, \text{\aonep{}}
\,\implies\, \text{\aonepp{}} \,\Longleftarrow \, \text{\aoneppK{}}.
\]
No other implications hold between the conditions in general.
\end{thm}

We prove the above theorem in several steps.
The implication \aoneppK{}$\implies$\aonepp{} follows by choosing $K=1$.
The implication \aone{}$\implies$\aonep{} has been proved in \cite[Proposition~4.1.5(a)]{HarH19}.
The final positive implication is proved in Lemma~\ref{lem:p=>pp}. 
The negative implications are as follows. 
\begin{itemize}
\item
Example~\ref{ex:a1p-not-a1} shows that \aonep{}$\ \ \not\!\!\!\!\implies$\aone{} 
which also implies that \aonepp{}$\ \ \not\!\!\!\!\implies$\aone{}. 
\item
Example~\ref{ex:a1ppK-not-a1p} shows that \aoneppK{}$\ \ \not\!\!\!\!\implies$\aonep{}
which also implies that \aoneppK{}$\ \ \not\!\!\!\!\implies$\aone{}, \newline
\aonepp{}$\ \ \not\!\!\!\!\implies$\aonep{} and 
\aonepp{}$\ \ \not\!\!\!\!\implies$\aone{}.
\item
Example~\ref{ex:a1-not-a1ppK} shows that \aone{}$\ \ \not\!\!\!\!\implies$\aoneppK{}
which also implies that \aonep{}$\ \ \not\!\!\!\!\implies$\aoneppK{} and 
\aonepp{}$\ \ \not\!\!\!\!\implies$\aoneppK{}.
\end{itemize}

\begin{lem}\label{lem:p=>pp}
\aonep{} implies \aonepp{}.
\end{lem}
\begin{proof}
Assume that $\phi \in \Phiw(\Omega)$ satisfies \aonep{}.
Let $\beta'\in(0,1]$ be from \aonep{} and $B'\in\balls$.
Let $t'\in[0,\infty]$ and assume that $|B'\cap\Omega|>0$ with  
\[
\phi^-_{B'}(t')\in\bigg[1,\frac1{ |B'|}\bigg].
\]

We choose a sequence $(a_k)_{k=1}^\infty \subset (0, 1)$ with $\lim_{k\to\infty}a_k=1$.
Fix $k\in\Z_+$.
Let $r_0$ be the radius of $B'$.
We can cover $B'$ by a sequence of balls $B_j^k\subset B'$ with radius $a_kr_0$.
We write
\[
A_k:=\{y\in B'\cap\Omega\;|\;\phi^-_{B'}(t')\le
\phi(y,t')\le a_k^{-1}\phi^-_{B'}(t')\}.
\]
Then $|A_k|>0$.
Since $A_k\subset B'=\bigcup_{j=1}^\infty B_j^k$,
we can choose $j_k\in\Z_+$ such that $|B_{j_k}^k\cap A_k|>0$.
We write $B^k:=B_{j_k}^k$.
Using \aonep{} we may choose $E_k\in\nlms$ such that
\[
\phi(y,t)\in\bigg[1,\frac1{|B^k|}\bigg]\implies
\phi(x,\beta't)\le\phi(y,t)
\]
for all $x,y\in(B^k\cap\Omega)\setminus E_k$
and all $t\in[0,\infty]$.

Since $|E_k|=0$, the set 
$(B^k\cap A_k)\setminus E_k$ is non-empty.
Let $y_0\in(B^k\cap A_k)\setminus E_k$.
Then
\[
1\leq\phi^-_{B'}(t')\le\phi(y_0,t')\le
a_k^{-1}\phi^-_{B'}(t')\le
\frac1{ a_{k}^n|B'|}=\frac1{|B^k|}.
\]
This yields that $\phi(y_0,t')\in[1,\frac1{|B^k|}]$.
Thus by \aonep{} and the above inequality we have 
\[
\phi(x,\beta't')\le\phi(y_0,t')
\le a_k^{-1}\phi^-_{B'}(t')
\]
for all $x\in(B^k\cap\Omega)\setminus E_k$.

Write $E:=\bigcup_{k=1}^\infty E_k$ and note that $|E|=0$.
Let $x_0\in(B'\cap\Omega)\setminus E$.
Since $B^k \subset B'$ and 
\[
\lim_{k\to\infty}|B^k|=\lim_{k\to\infty}a_k^n\,|B'|=|B'|,
\]
there exists an index $k_0$ such that $x_0 \in B^k$ for all $k \ge k_0$.
If $k\geq k_0$ then
$x_0\in(B^k\cap\Omega)\setminus E_k$, and hence
\[
\phi(x_0,\beta't')\le a_k^{-1}\phi^-_{B'}(t').
\]
Since $\lim_{k\to\infty}a_k=1$, and $x_0\in(B'\cap\Omega)\setminus E$
was arbitrary, we obtain
$\phi^+_{B'}(\beta't')\le\phi^-_{B'}(t')$.
Thus we have shown that \aonep{} implies \aonepp{}.
\end{proof}

The next example shows that \aonep{} does not imply \aone{}, and hence it gives a negative answer to Question 4.1.4 of \cite{HarH19}.

\begin{example}\label{ex:a1p-not-a1}
Let $\Omega=(0,1)$ and define $\phi:\Omega\times[0,\infty]\to[0,\infty]$ by
\[
\phi(x,t):=\begin{cases}
0 & \text{if }t\leq x;\\
\infty & \text{if }t>x.
\end{cases}
\]
To show that $\phi\in\Phiw(\Omega)$, we first note that
$\phi$ satisfies conditions (2)--(4) in Definition~\ref{def:weak-Phi-function}.
For every $t\in[0,\infty]$ the function $x\mapsto\phi(x,t)$ is measurable.
For every $x\in\Omega$ the function
$t\mapsto\phi(x,t)$ is increasing and left-continuous.
Hence \cite[Theorem~2.5.4]{HarH19} implies that 
the measurability condition (1) is satisfied and so $\phi\in\Phiw(\Omega)$.

To show that $\phi$ satisfies \aonep{}, let $B\in\balls$.
Suppose that $x,y\in B\cap\Omega$ and $t\in[0,\infty]$.
Since $\phi(y,t)$ equals either $0$ or $\infty$ and $|B|>0$,
we have $\phi(y,t)\notin[1,\frac1{|B|}]$.
Thus, the  implication 
\[
\phi(y,t)\in\bigg[1,\frac1{|B|}\bigg]\implies
\phi(x, t)\le\phi(y,t)
\]
is vacuously true. 
Hence \aonep{} is satisfied with $\beta'=1$ and $E=\emptyset$. 

Note that for every $x\in\Omega$,
\[
\phi^{-1}(x,1)
=\inf\{t\ge 0\mid\phi(x,t)\geq 1\}
=\inf\{t\ge 0\mid\phi(x,t)=\infty\}
=x.
\]
Choosing $B=(0,1)$, $x=\frac12$, $y_i\searrow 0$ and $t=1$, we see from 
\[
0 < \beta \phi^{-1}(x,1) \not\le \phi^{-1}(y_i, 1) \to 0 
\]
that \aone{} does not hold. 
\end{example}

The next example shows that \aoneppK{} does not imply \aonep.

\begin{example}\label{ex:a1ppK-not-a1p}
We first define $\phi$.
Let $\Omega:=(0,1)$ and let $(q_k)_{k=1}^\infty$ be an enumeration of $\Omega\cap \Q$.
For every $k\in\Z_+$ choose an open line segment
$I_k\subset\Omega$, such that $|I_k|=3^{-k}$ and $q_k\in I_k$.
We define $A_k :=I_k\setminus\bigcup_{j=k+1}^\infty I_j$.
If $k\neq j$, then $A_k\cap A_j=\emptyset$.
Every $A_k$ is measurable, and 
\[
|A_k|\ge |I_k|-\sum_{j=k+1}^\infty|I_j|
= 3^{-k}-\sum_{j=k+1}^\infty3^{-j} = \frac12 3^{-k}>0.
\]
Let $A_0:=(0,1)\setminus\bigcup_{k=1}^\infty A_k$.
Then $A_0$ is measurable, and 
\[
|A_0|\ge |\Omega|-\sum_{k=1}^\infty|I_k|
= 1-\sum_{k=1}^\infty3^{-k} = \frac12>0.
\]

We define
\[
\phi(x,t):=\sum_{k=0}^\infty\frac t{k+1}\chi_{A_k}(x).
\]
Because the sets $A_k$ are disjoint, we have
\[
x\in A_k\implies\phi(x,t)=\frac t{ k+1}.
\]
This implies that $\phi$ satisfies the increasing and limit properties (2)--(4)
from the definition of $\Phiw(\Omega)$.
Also $t\mapsto\phi(x,t)$ is continuous for every $x\in \Omega$.
If $t\in[0,\infty]$, then $x\mapsto\frac t{ k+1}\chi_{A_k}(x)$
is measurable. Thus for a fixed $t$, 
\[
\phi(\cdot,t)=\sum_{k=0}^\infty\frac t{ k+1}\chi_{A_k}(\cdot)
\]
is measurable.
By \cite[Theorem~2.5.4]{HarH19},
we conclude that (1) also holds and so $\phi\in\Phiw(\Omega)$.

We next show that \aoneppK{} holds.
Let $K\in[1,\infty)$, $B\in\balls$ and $t\in[0,\infty]$.
If $t=\infty$, then $\phi^-_B(t)=\infty$ and there is nothing to check.
Suppose $t<\infty$.
Since the sequence $(q_k)_{k=1}^\infty$ is dense in $\Omega$,
we may choose a subsequence $(q_{k_j})_{j=1}^\infty$ that converges to a point of  $B \cap \Omega$.
Since $q_{k_j}\in I_{k_j}$ and
\[
\lim_{j\to\infty}|I_{k_j}|=\lim_{j\to\infty}3^{-k_j}=0,
\]
we may choose $j_0\in\N$ such that
$I_{k_j}\subset B$ for all $j\ge j_0$.
If $j\geq j_0$, then $A_{k_j}\subset I_{k_j}\subset B$.
Since $|A_{k_j}|>0$, we have
\[
\phi^-_{B}(t)\le\phi^-_{A_{k_j}}(t)=\frac{t}{ k_j+1}.
\]
Using $\lim_{j\to\infty}k_j=\infty$, we obtain
\[
\phi^-_{B}(t)=0.
\]
Thus $\phi^-_{B}(t)\notin[1,\frac{K}{|B|}]$ and there is nothing to check in 
the condition, so \aoneppK{} holds.

We then show that \aonep{} does not hold.
Let $\beta\in(0,1]$, $E'\in\nlms$ and $B:=(0,1)$.
We choose $k\in\Z_+$ such that $\beta(k+1)>1$.
Since $|A_{k}|>0$, we may choose $y\in A_{k}\setminus E'$, and since
 $|A_0|>0$, we may choose $x\in A_0\setminus E'$.
Then $x,y\in (B\cap\Omega)\setminus E'$.
Since $y\in A_{k}$, by choosing $t=k+1$ we obtain
\[
\phi(y,t)=\frac{t}{ k+1}=1\in\bigg[1,\frac1{|B|}\bigg].
\]
On the other hand, since $x\in A_0$, 
\[
\phi(x,\beta t)=\frac{\beta t}{0+1}=
\beta(k+1)>1=\phi(y,t).
\]
Thus \aonep{} does not hold.
\end{example}

The next example shows that \aone{} does not imply \aoneppK{}.

\begin{example}\label{ex:a1-not-a1ppK}
For every $j=0, 1, 2, \ldots$, we define the interval $I_j:=(3j,3j+1)$.
The intervals $I_j$ are pairwise disjoint and any interval of length at most 1 intersects 
at most one of them. 

We define $\Omega:=\bigcup_{j=0}^\infty I_j$ and $\phi:\Omega\times[0,\infty]\to[0,\infty]$ by
\[
\phi(x,t)=\sum_{j=0}^\infty j!t \chi_{I_j}(x).
\]
To show that $\phi\in\Phiw(\Omega)$, we first note that
$\phi$ satisfies conditions (2)--(4) in Definition~\ref{def:weak-Phi-function}.
For every $t\in[0,\infty]$ the function $x\mapsto\phi(x,t)$ is measurable.
Since $t\mapsto\phi(x,t)$ is left-continuous, the measurability condition (1) 
follows \cite[Theorem~2.5.4]{HarH19}.

We show that $\phi$ satisfies \aone{} with $\beta=1$ and $E=\emptyset$.
Let $B\in\balls$. If $|B|>1$, then $[1,\frac1{|B|}]=\emptyset$ and there is 
nothing to prove. So we may assume that $|B|\le 1$.
Suppose that $x,y\in B\cap\Omega$ and $t\in[0,\frac1{|B|}]$.
Since $|B|\le 1$, there exists $j\ge 0$ such that $B\cap\Omega=B\cap I_j$.
Thus $x,y\in I_j$ so that
\[
\phi(x,t)=\phi(y,t)=j!t
\quad\text{and}\quad
\phi^{-1}(x,t)=\phi^{-1}(y,t)=\frac t{j!}.
\]
Hence $\phi^{-1}(x,t)\le\phi^{-1}(y,t)$ so 
\aone{} is satisfied with $\beta=1$ and $E=\emptyset$.

To show that \aoneppK{} is not satisfied,
choose $K=4$ and suppose that $\beta\in(0,1]$.
Choose $j\in\Z_+$ such that $(j+1)\beta>1$ and let $B=(3j,3j+4)$.
Then $B\cap\Omega=I_j\cup I_{j+1}$, therefore
\[
\phi^-_B(t)=\min\{\phi^-_{I_j}(t),\phi^-_{I_{j+1}}(t)\}
=\min\{j!t,(j+1)!t\}=j!t.
\]
Choose $t=\frac1{j!}$.
Since $|B|=K=4$, we have $\phi^-_B(t)=1\in[1,\frac K{|B|}]$.
But
\[
\phi^+_B(\beta t)=\max\{j!\beta t,(j+1)!\beta t\}=(j+1)\beta>1=\phi^-_B(t)
\]
so \aoneppK{} does not hold.
\end{example}

\section{Equivalence of (A1)-type conditions}
\label{sect:A1-equivalence}

In practice the non-equivalence of the \aone{}-conditions shown in the previous section is 
not so serious, since the following fundamental condition ensures their equivalence, 
as we prove in this section. 

\begin{definition}\label{def:a0}
We say that a function $\phi \in \Phiw(\Omega)$ satisfies \azero{} if there exists $\beta_0 \in (0,1]$ such that $\phi(x,\beta_0) \le 1 \le \phi(x, \frac{1}{\beta_0})$ for a.e.\ $x \in \Omega$.
\end{definition}

\begin{thm}\label{thm:A1-equivalence}
Let $\Omega\subset\R^n$ be an open set.
If $\phi \in \Phiw(\Omega)$ satisfies \azero, then conditions
\aone, \aonep, \aonepp{}, and \aoneppK{} are equivalent.
\end{thm}

The implications from the theorem that do not require \azero{} were given in 
Theorem~\ref{thm:A1-implications}. 
Furthermore, \aonep{} $\implies$ \aone{} under \azero{} follows by Corollary 4.1.6 of \cite{HarH19}.
We complete the proof of the above theorem by two new results, Lemmas~\ref{lem:pp=>ppK} and 
\ref{lem:pp=>p}. 

The following lemma follows from the proof of \cite[Lemma 2.5.16]{HarH19}.
 
\begin{lem}\label{lem:phiMinusAInc}
Let $\phi \in \Phiw(\Omega)$ and let $A \subset \Omega$ be measurable with positive measure.
Then $\phi_A^-$ satisfies \ainc{1} with the same constant as $\phi$.
\end{lem}

\begin{lem}\label{lem:pp=>ppK}
Suppose that $\phi \in \Phiw(\Omega)$ satisfies \azero{}. Then \aonepp{} implies \aoneppK{}.
\end{lem}

\begin{proof}
Let $B$ be a ball, $K \in [1, \infty)$ and $t\in (0,\infty)$.
(The cases $t=0$ and $t= \infty$ are trivial.)
We assume that $B \cap \Omega$ is non-empty and 
\[
\phi_B^-(t)
\in \bigg[1, \frac K{|B|}\bigg].
\]
By \ainc{1} and Lemma \ref{lem:phiMinusAInc},
\[
\phi_B^-(K^{-1}a^{-1}t)
\le K^{-1}\phi_B^-(t)
\le \frac{1}{|B|}.
\]

Suppose first that $|B| > 1$.
Then $\phi_B^-(K^{-1}a^{-1}t) < 1$, which implies that $K^{-1}a^{-1}t < \beta_0^{-1}$ by \azero{}.
Since $\phi_B^+$ is increasing, \azero{} implies that
\[
\phi_B^+(\beta_0^2K^{-1}a^{-1}t)
\le \phi_B^+(\beta_0)
\le 1
\le \phi_B^-(t).
\]
Suppose then that $|B| \le 1$.
If $\phi_B^-(K^{-1}a^{-1}t) < 1$, then, as above, we find that $\phi_B^+(\beta_0^2K^{-1}a^{-1}t) \le \phi_B^-(t)$.
If on the other hand $\phi_B^-(K^{-1}a^{-1}t) \geq 1$, then
\[
\phi_B^-(K^{-1}a^{-1}t) \in \bigg[1,\frac{1}{|B|} \bigg].
\]
Thus \aonepp{} and the fact that $\phi_B^-$ is increasing imply that
\[
\phi_B^+(\beta'' K^{-1}a^{-1}t)
\le \phi_B^-(K^{-1}a^{-1}t)
\le \phi_B^-(t).
\]
Since $\phi_B^+$ is increasing, \aoneppK{} holds with the choice 
$\beta_K'' := \beta_0^2\beta''K^{-1}a^{-1}$.
\end{proof}

\begin{lem}\label{lem:pp=>p}
Suppose that $\phi \in \Phiw(\Omega)$ satisfies \azero{}. Then \aonepp{} implies \aonep{}.
\end{lem}
\begin{proof}
Assume that $\phi\in \Phiw(\Omega)$ satisfies \aonepp{} with $\beta''\in(0,1]$.
Let $\beta\in(0,\beta'')$ and $B\in\balls$ with $|B\cap\Omega|>0$.
We write
\[
A:=\bigg\{t\in[0,\infty]\;\Big|
\;1\leq\phi^-_{B}(t)\le\frac1{|B|}\bigg\}.
\]
We choose a countable dense subset $(t_k)_{k=1}^\infty \subset [0, \infty)$ with 
$t_1 := \inf \{t \ge 0 : \phi^-_B(t) \ge 1\}$, where $t_1< 1/\beta_0$ by \azero{}.
 
For every $k$ we define
\[
E_k:=\{y\in B\cap\Omega\;|\;
\phi^-_{B}(t_k)>\phi(y,t_k)\hbox{ or }
\phi^+_{B}(\beta''t_k)<\phi(y,\beta''t_k)\},
\]
and note that $|E_k|=0$.
Moreover, we define
\[
F
:=\{y\in\Omega\cap B\;|\;
t\mapsto\phi(y,t)\hbox{ is not increasing}\},
\]
and, for $\beta_0$ from \azero{}, 
\[
G
:=\{y\in\Omega\cap B\;|\;
\phi(y,\beta_0)>1\hbox{ or }\phi(y, \tfrac1{\beta_0})<1\hbox{ or }\phi(y,\infty)<\infty\}.
\]
Then $E:= \bigcup_{k=1}^\infty E_k\cup F\cup G$ is a null set.

Let $y\in (B\cap\Omega)\setminus E$ and $t>0$ with 
\[
\phi(y,t)\in\bigg[1,\frac1{|B|}\bigg].
\]
Assume first that $\phi^-_B(t) < 1$. By \azero{}, 
$\phi(x, \beta_0) \le 1 \le \phi(x, \frac1{\beta_0})$ for every $x \in (B\cap \Omega) \setminus E$, thus also $\phi^-_B(\beta_0) \le 1 \le \phi^-_B(\frac1{\beta_0})$. Hence $t < \frac1{\beta_0}$ 
so that 
\[
\phi(x, \beta^2_0 t) \le \phi(x,\beta_0) \le 1 \le \phi(y, t)
\]
for every $x \in (B\cap \Omega)\setminus E$. This is \aonep{} with constant $\beta_0^2$.

Assume next that $\phi^-_B(t) \ge 1$. If $t>t_1$, then we choose $k$ with 
$t_k\in [\frac\beta{\beta''}t, t]$ and $\phi^-_B(t_k) \ge 1$. 
If $t=t_1$, we choose $k = 1$ so that $\phi^-_B(t_k) \ge 1$. Since 
$\phi$ is increasing, $\phi^-_B(t_k) \le \phi(y,  t_k)\le \phi(y, t) \le \frac1{|B|}$, 
so that $t_k\in A$.  
Since $\phi$ is increasing and satisfies \aonepp{}, we obtain
\[
\phi(x,\beta t)\le
\phi(x,\beta''t_k)\le
\phi^+_{B}(\beta'' t_k)\le\phi^-_{B}(t_k)\le
\phi(y,t_k)\le \phi(y, t)
\]
for every $x\in (B\cap \Omega)\setminus E$.
Thus \aonep{} holds also in this case, with constant $\beta$.

Thus \aonep{} holds in all cases, with constant $\min\{\beta_0^2, \beta\}$.
If $|B \cap \Omega|=0$ then this can be chosen to be the exceptional set, and  \aonep{} follows.
\end{proof}


\section{Compact embedding}
\label{sect:compact}

We improve the compact Sobolev embedding from \cite[Theorem~6.3.8]{HarH19} 
(see also \cite{CruH18})
by replacing the assumption $\phi\in \Phiw(\Rn)$ with the much more 
natural $\phi\in \Phiw(\Omega)$. This answers Question~6.3.6 of \cite{HarH19} positively in the case $\phi$ satisfies \adec{q} with $q<n$. 
We note that Cianchi and Diening \cite{CiaD24} have recently relaxed the condition 
$q<n$ in a sharp way but they appear also to deal only with the case $\Omega=\Rn$. 

\begin{thm}[Compact Sobolev embedding]\label{thm:compact2}
Let $\phi\in \Phiw(\Omega)$ satisfy \azero{}, \aone{} and \adec{q} 
for $q\in [1,n)$ and let $\Omega \subset \Rn$ be a bounded domain. Suppose that $\psi_\alpha\in \Phiw(\Omega)$ satisfies
$\tau^{-\alpha} \phi^{-1}(x,\tau)\approx \psi_\alpha^{-1}(x,\tau)$ for some $\alpha \in[0, \frac1n)$.
Then 
\[
W^{1,\phi}_0(\Omega) \hookrightarrow\hookrightarrow L^{\psi_\alpha}(\Omega). 
\]
Moreover, if $\Omega$ is a John domain and $\phi$ satisfies also \ainc{p} for 
some $p>1$, then 
\[
W^{1,\phi}(\Omega) \hookrightarrow\hookrightarrow L^{\psi_\alpha}(\Omega). 
\]

\end{thm}
\begin{proof}
By the classical compact embedding, 
\[
W^{1,\phi}_0(\Omega) \hookrightarrow W^{1,1}_0(\Omega) \hookrightarrow\hookrightarrow L^1(\Omega).
\]
Denote by $\psi_{1/n}$ a weak $\Phi$-function satisfying $\tau^{-1/n} \phi^{-1}(x,\tau)\approx \psi_{1/n}^{-1}(x,\tau)$ which exists by \cite[Lemma 5.2.3]{HarH19}.
By the generalized Orlicz space Sobolev embedding \cite[Corollary~6.3.4]{HarH19}, 
\[
W^{1,\phi}_0(\Omega) \hookrightarrow L^{\psi_{1/n}}(\Omega).
\]
In $L^{\psi_{1/n}}(\Omega)$ the weak $\Phi$-function $\psi_{1/n}$ can be replaced by an equivalent convex $\Phi$-function by \cite[Theorem 2.5.10]{HarH19}, which makes the space a Banach space.
By Calder\'on's interpolation theorem \cite{Calderon},
\[
W^{1,\phi}_0(\Omega) \hookrightarrow\hookrightarrow 
\big[L^1(\Omega), L^{\psi_{1/n}}(\Omega)\big]_\theta
\]
for any $\theta\in (0, 1)$. 

If $\Omega$ is a John domain, then $W^{1,\phi}(\Omega) \hookrightarrow W^{1, 1}(\Omega) \hookrightarrow\hookrightarrow L^1(\Omega)$ by \cite{Boj87}, 
and $W^{1,\phi}(\Omega) \hookrightarrow L^{\psi_{1/n}}(\Omega)$ by \cite[Corollary~6.3.3]{HarH19}. As in the previous case 
Calder\'on's interpolation theorem implies
\[
W^{1,\phi}(\Omega) \hookrightarrow\hookrightarrow 
\big[L^1(\Omega), L^{\psi_{1/n}}(\Omega)\big]_\theta
\]
for any $\theta\in (0, 1)$.

We complete the proof by showing that $\theta$ can be 
chosen such that $\big[L^1(\Omega), L^{\psi_{1/n}}(\Omega)\big]_\theta 
\hookrightarrow L^{\psi_\alpha}(\Omega)$.
By \cite[Theorem~5.5.1]{HarH19}, 
\[
\big[L^1(\Omega), L^{\psi_{1/n}}(\Omega)\big]_\theta = L^{\phi_\theta}(\Omega), 
\]
where
\[
\phi_\theta^{-1}(x, \tau) 
= 
\tau^{1-\theta} ( \psi_{1/n}^{-1}(x,\tau))^\theta.
\]
By the definition of $\psi_\alpha$, we obtain that 
\[
\phi_\theta^{-1}(x, \tau)
\approx 
\tau^{1-\theta} ( \tau^{-1/n} \phi^{-1}(x,\tau))^\theta
=
\tau^{1-(1+1/n)\theta} (\phi^{-1}(x,\tau))^\theta.
\]
To prove the desired embedding, it suffices to show that there exists $\theta\in (0, 1)$ with 
$\phi_\theta^{-1} \lesssim \psi_\alpha^{-1}$ for all large 
values of $\tau$ (since $\Omega$ is bounded). 
By the definition of $\psi_\alpha$, we need to show that 
\[
\tau^{1-(1+1/n)\theta} (\phi^{-1}(x,\tau))^\theta 
\lesssim 
\tau^{-\alpha} \phi^{-1}(x,\tau)
\]
or, equivalently, that $\tau^{1+\alpha-(1+1/n)\theta} \lesssim 
(\phi^{-1}(x,\tau))^{1-\theta}$.
By \cite[Proposition~2.3.7(b)]{HarH19}, $\phi^{-1}$ satisfies \ainc{1/q}. Therefore, by \azero{}
\[
\phi^{-1}(x,\tau) \ge \tfrac1a \tau^{\frac1q} \phi^{-1}(x, 1) \gtrsim \tau^{\frac1q}.
\]
Thus the required inequality holds for $\tau\ge 1$ provided that 
$\frac{1-\theta}q\ge 1+\alpha-(1+\frac1n)\theta$, i.e.\ 
\[
\theta \ge \frac{1+\alpha-\frac1q}{1+\frac1n -\frac1q}.
\]
Since $\alpha\in [0, \frac1n)$, the right-hand side is less than one, so it is possible to choose such a 
$\theta$. Then $\big[L^1(\Omega), L^{\psi_{1/n}}(\Omega)\big]_\theta \hookrightarrow L^{\psi_\alpha}(\Omega)$ and the proof is complete.
\end{proof}
%



\section*{AI statement}
The paper has been written by the authors. The authors used Claude AI (Anthropic) to detect errors in the proofs, to suggest corrections, and to improve the language and formatting. All changes were verified by the authors, who are responsible for the content.

\section*{Declaration of Competing Interest}
There are no financial or non-financial interests that are directly or indirectly related to the work submitted for publication.

\section*{Data availability}
No data was used for the research described in the article.

\end{document}